\documentclass[11pt,a4paper]{article}
\usepackage[margin=28mm,headheight=14pt]{geometry}
\usepackage{amsmath,amssymb,amsthm,mathtools,mathrsfs}
\usepackage[T1]{fontenc}
\usepackage{lmodern,microtype}
\usepackage{xcolor,fancyhdr,booktabs,array,enumitem}
\usepackage[colorlinks=true,linkcolor=blue!45!black,urlcolor=blue!45!black,citecolor=blue!45!black]{hyperref}
\hypersetup{pdfauthor={Zhuoqi Li, Jianyu Mao, Linfeng Zhou},pdftitle={Rigidity of Minkowski Norms with Flat Hessian Metrics},bookmarksnumbered=true,bookmarksdepth=2}
\newtheorem{theorem}{Theorem}[section]
\newtheorem{proposition}[theorem]{Proposition}
\newtheorem{lemma}[theorem]{Lemma}

\theoremstyle{definition}

\theoremstyle{remark}

\newcommand{\R}{\mathbb R}
\newcommand{\C}{\mathbb C}
\newcommand{\Z}{\mathbb Z}

\newcommand{\dd}{\mathrm d}
\newcommand{\id}{\mathrm{Id}}
\DeclareMathOperator{\rank}{rank}
\DeclareMathOperator{\tr}{tr}

\DeclareMathOperator{\Hess}{Hess}
\setlist[enumerate]{leftmargin=2em,itemsep=0.25em,topsep=0.35em}
\title{Rigidity of Minkowski Norms with Flat Hessian Metrics}
\author{Zhuoqi Li \and Jianyu Mao \and Linfeng Zhou}
\date{}
\begin{document}
\maketitle
\thispagestyle{empty}
\begin{abstract}
We settle the Laugwitz conjecture: a smooth, strongly convex Minkowski norm on a real vector space is Euclidean if its Hessian metric is flat on the punctured space. Reversibility is not assumed. The cone representation of the Hessian metric reduces the problem to a commuting Codazzi cubic on a round sphere. A family of unitary connections then provides a frame map. The rank of the cubic and its nonzero eigenlines are constant along each fibre of this map. A flow-area argument on a two-dimensional integral leaf excludes rank \(m-2\) and completes the proof in dimension four. In higher dimensions, we control eigenframe monodromy, extend the associated closed one-forms through lower-rank sets, and obtain a contradiction from a compact regular level set.
\end{abstract}
\par\medskip
\section{Introduction}
\subsection{Background and related work}
The conjecture originates with Laugwitz \cite{Laugwitz} and, informally, predicts that a Minkowski norm must be Euclidean whenever its Hessian metric is flat away from the origin. Subsequent work has obtained rigidity by exploiting different kinds of structure: reversibility in Brickell's theorem \cite{Brickell}, prescribed linear \(\mathrm{SO}(k)\times\mathrm{SO}(n-k)\) symmetry in the work of Xu and Matveev \cite{XuMatveev}, and isoparametric foliations on the unit sphere in Xu's study of induced Minkowski norms \cite{XuIsoparametric}. In dimension three, Mao and Zhou took a different route, deriving the conclusion from a vanishing theorem for commuting Codazzi cubics on closed surfaces \cite[Corollary~3.3]{MaoZhou}. For real-analytic Minkowski norms, Li and Liu established flat-Hessian rigidity in dimensions at least three \cite{LiLiu}.

\begin{theorem}[Flat Hessian rigidity]\label{thm:main}
Let \(V\) be a real vector space of dimension \(n\ge4\), and let
\[
F:V\setminus\{0\}\longrightarrow(0,\infty)
\]
be smooth and positively homogeneous of degree one. If
\[
g=D^2\!\left(\frac{F^2}{2}\right)
\]
is positive definite and its Levi--Civita curvature vanishes everywhere on \(V\setminus\{0\}\), then there is a positive definite symmetric bilinear form \(q\) on \(V\) such that
\[
F(y)^2=q(y,y)\qquad(y\ne0).
\]
\end{theorem}

Here \(D\) is the standard flat connection determined by the linear structure of \(V\). The conclusion is stated directly in the original linear coordinates. The theorem concerns a single Minkowski norm and requires neither reversibility nor a prescribed symmetry group.

The starting point shared with \cite{MaoZhou} is the curvature identity
\[
R^g(X,Y)=-[C_X,C_Y]
\]
together with the Codazzi symmetry of the Cartan cubic. The cone formula gives curvature one on the indicatrix at the outset, and the remaining commuting Codazzi cubic is treated by the frame and level-set arguments below. The two-dimensional argument in Section~\ref{sec:residual} takes place on an integral leaf with boundary, not on a closed surface: finite curvature-weighted area and a logarithmic flow estimate exclude rank \(m-2\). The other ranks are treated by the global frame and level-set arguments described below.

\subsection{Organization of the proof}
Write \(m=n-1\) for the dimension of the indicatrix. The proof proceeds in five steps.
\begin{enumerate}
    \item \textbf{Cone reduction.} Section~\ref{sec:cone} identifies the punctured space with a Euclidean cone over a round sphere. Flatness becomes commutation and Codazzi symmetry for a cubic tensor \(C\). Simultaneous diagonalization defines its eigenlines and the closed eigenforms \(\alpha_i=\lambda_i e_i^\flat\).
    \item \textbf{Frame fibres.} Section~\ref{sec:frames} introduces a unitary family \(H_\sigma\) and the frame map \(\Psi=H_1|_{S^m}\). On each fibre of \(\Psi\), the rank and the nonzero eigendirections of \(C\) are constant. Minimizing a height function yields a point of full angular rank.
    \item \textbf{Rank exclusion and dimension four.} Section~\ref{sec:residual} constructs a two-dimensional leaf near a fibre of rank \(m-2\) and derives a contradiction from a flow preserving curvature-weighted area after a change of time. Section~\ref{sec:four} combines this exclusion with Alexander duality and a regular-level argument to finish the case \(n=4\).
    \item \textbf{Global eigenforms in higher dimensions.} For \(m\ge4\), Sections~\ref{sec:modal-monodromy} and~\ref{sec:extension-modal} first remove the monodromy of the signed eigenframe on the high-rank set and then extend the eigenforms continuously through all lower ranks. The analysis uses the atomic parts of phase measures, a finite graph of great-circle arcs, and descending induction on rank.
    \item \textbf{Regular-level contradiction.} Section~\ref{sec:phase-fibre} assembles the primitives of the eigenforms into a Vandermonde system. A quantitative critical-image estimate provides a compact regular level set contained in the high-rank set. Every smooth function on this compact level has a critical point, which contradicts the independence supplied by the Vandermonde matrix.
\end{enumerate}

Theorem~\ref{thm:main} also applies to the higher-dimensional Landsberg--Berwald rigidity results for closed and open manifolds \cite{LiMaoZhouClosedHigher,LiMaoZhouOpen}. Whenever an entire indicatrix in either argument has constant sectional curvature one, the associated Hessian metric is flat on the punctured vector space. Theorem~\ref{thm:main} then gives the Euclidean conclusion directly and simplifies the corresponding steps in both proofs.

\section{Cone development and the Codazzi cubic}\label{sec:cone}
Set
\[
E=\frac{F^2}{2},\qquad \Sigma=\{F=1\},\qquad m=n-1.
\]
Following the normalization of \cite[Section~3]{MaoZhou}, write
\[
 g_{ij}=E_{ij},\qquad C_{ijk}=\tfrac12 E_{ijk},\qquad
 h=g|_{T\Sigma},
\]
where subscripts of \(E\) denote derivatives in the original linear coordinates \(y\). We reserve \(D\) for the original affine derivative, \(\nabla^g\) for the Levi--Civita connection of \(g\), \(\nabla^0\) for Cartesian differentiation in developed coordinates, and \(\nabla\) for the round connection on the sphere.

\subsection{The cone metric}
Euler's identities for \(E\) give
\begin{equation}\label{eq:euler}
y^iE_i=2E,\qquad y^iE_{ij}=E_j,\qquad y^iE_{ijk}=0.
\end{equation}
Equivalently,
\[
DE_y(X)=g_y(y,X),\qquad g_y(y,y)=2E(y),\qquad D^3E_y(y,X,Y)=0.
\]
Because \(g\) is homogeneous of degree zero, the map \((r,u)\mapsto ru\) identifies \(V\setminus\{0\}\) with the cone
\[
(0,\infty)\times\Sigma,\qquad g=\dd r^2+r^2h.
\]
Indeed, its differential sends \((a,X)\) to \(au+rX\), and at \(u\in\Sigma\),
\[
g_u(u,u)=1,\qquad g_u(u,X)=DE_u(X)=0.
\]
For tangent fields extended independently of \(r\), the cone connection satisfies
\[
\nabla^g_XY=\nabla_XY-rh(X,Y)\partial_r,
\qquad
\nabla^g_X\partial_r=r^{-1}X.
\]
Consequently, the tangential curvature is
\[
R^g(X,Y)Z\big|_{T\Sigma}
=R^h(X,Y)Z-h(Y,Z)X+h(X,Z)Y.
\]
Since \(R^g=0\), the metric \(h\) has constant sectional curvature one.

Radial projection in any auxiliary Euclidean norm shows that \(\Sigma\) is compact and smoothly diffeomorphic to \(S^m\). As \(m\ge3\), it is simply connected. The complete curvature-one metric \(h\) is therefore the round metric. Extending an isometry radially gives developed Cartesian coordinates \(z\) on the whole punctured space. These coordinates need not be linearly related to the original coordinates \(y\).

\subsection{Flatness in diagonal form}
On the cone define the endomorphism-valued one-form
\[
A=\nabla^g-D,\qquad g(A_XY,Z)=C(X,Y,Z).
\]
In the original linear coordinates, the Christoffel formula yields
\[
A^k{}_{ij}=g^{k\ell}C_{ij\ell}.
\]
Put \(M=g^{-1}\dd g=2A\). Differentiating \(g^{-1}g=\id\) gives
\[
\dd(g^{-1})=-g^{-1}(\dd g)g^{-1},\qquad
\dd M=-M\wedge M,
\]
and hence
\[
R^g=\dd A+A\wedge A=-A\wedge A,
\qquad (A\wedge A)(X,Y)=[A_X,A_Y].
\]
In developed Cartesian coordinates, \(\nabla^g=\nabla^0\) and \(D=\nabla^0-A\). Flatness of \(D\) gives \(\dd A=0\). Thus
\begin{equation}\label{eq:cubic}
[A_X,A_Y]=0,\qquad \dd A=0,\qquad A_Xz=0,
\end{equation}
and
\[
A(X,Y,Z)=\langle A_XY,Z\rangle
\]
is symmetric in its three tensor slots. The radial identity follows from \eqref{eq:euler}. In developed coordinates, closedness means
\[
(\nabla^0_XA)_Y=(\nabla^0_YA)_X.
\]
Combining this exchange rule with the tensor symmetries gives full symmetry in the three tensor slots and the derivative slot. Restriction to the round sphere therefore yields a Codazzi cubic: the additional cone terms contain a radial slot and vanish.

\begin{lemma}[Diagonalization and closed eigenforms]\label{lem:modal}
At each angular point there is an orthonormal frame in which
\[
C=\sum_{j=1}^m\lambda_j(e_j^\flat)^3.
\]
The lines \(\R e_j\) with \(\lambda_j\ne0\), called the \emph{nonzero eigenlines}, are uniquely determined as an unordered family. If such a line varies smoothly on an open set, then the sign-independent \emph{eigenform}
\[
\alpha_j=\lambda_j e_j^\flat
\]
is closed there. The same conclusion holds for every slot of a smooth full eigenframe, including a slot with \(\lambda_j=0\).
\end{lemma}
\begin{proof}
The insertions \(C_X\) are commuting self-adjoint operators and can therefore be simultaneously diagonalized. Total symmetry forces every component with three distinct indices to vanish. An insertion with distinct nonzero eigenvalues on the nonzero eigenlines and zero on their orthogonal complement identifies each such line as a simple eigenspace. Smooth spectral projection consequently gives smooth local eigenlines wherever the corresponding eigenvalues remain isolated.

Let \(e=e_j\) be a smooth unit eigenvector. For \(X\perp e\), comparing the Codazzi terms with three copies of \(e\) gives
\begin{equation}\label{eq:eigenform-normal}
X\lambda_j=\lambda_j\langle\nabla_e e,X\rangle .
\end{equation}
For \(X,Y\perp e\), comparison of \((\nabla_XC)(Y,e,e)\) and \((\nabla_YC)(X,e,e)\) gives
\begin{equation}\label{eq:eigenform-tangent}
\lambda_j\langle\nabla_Xe,Y\rangle
=\lambda_j\langle\nabla_Ye,X\rangle .
\end{equation}
Equations \eqref{eq:eigenform-normal}--\eqref{eq:eigenform-tangent} are precisely the normal and tangential components of
\[
\dd(\lambda_je^\flat)=0.
\]
Neither calculation divides by \(\lambda_j\), so the conclusion remains valid when \(\lambda_j=0\), provided the full eigenframe is smooth.
\end{proof}

The \emph{angular rank} is the number of nonzero eigenlines. If \(A=0\), then \(g\) is constant in the original linear coordinates. Integrating the Hessian and using positive two-homogeneity prove Theorem~\ref{thm:main}. We henceforth assume, for contradiction, that \(A\) is not identically zero.

\section{The frame map and constancy of rank}\label{sec:frames}
\subsection{A unitary family of connections}
For each real \(\sigma\), let \(H_\sigma\) be the unitary solution of
\begin{equation}\label{eq:pencil}
\dd H_\sigma=-i\sigma A H_\sigma,
\qquad H_\sigma(z_0)=I
\end{equation}
at a fixed basepoint \(z_0\). The connection has curvature
\[
i\sigma\,\dd A-\sigma^2A\wedge A=0,
\]
and simple connectedness gives global existence and uniqueness. The radial equation makes \(H_\sigma\) homogeneous of degree zero. Define
\[
Y_\sigma(z)=H_\sigma(z)^{-1}z.
\]
Differentiating \(H_\sigma^{-1}\) and using \(A_Xz=0\) gives
\[
(\partial_XH_\sigma^{-1})z
=i\sigma H_\sigma^{-1}A_Xz=0,
\]
so that
\begin{equation}\label{eq:imm}
\nabla^0_XY_\sigma=H_\sigma^{-1}X.
\end{equation}
Thus \(Y_\sigma\) is an isometric immersion for the real Euclidean inner product. Its angular part maps \(S^m\) isometrically into the unit sphere of \(\C^n\).

For \(\sigma\ne0\), the angular image contains no antipodal pair. Otherwise the source points would be antipodal by the distance inequality. Every source great semicircle joining them would map to a minimizing path of length \(\pi\), hence to a target great semicircle. The initial-velocity formula \eqref{eq:imm} would then make the entire angular map the restriction of one real-linear isometry. Radial homogeneity would extend this linearity to the cone, and differentiating \eqref{eq:imm} would give \(A=0\), contrary to the standing assumption.

\subsection{Fibres of the frame map}
Let
\[
\Psi=H_1|_{S^m}.
\]
If \(\Psi(z)=\Psi(w)\), then \(z\) and \(w\) are not antipodal. The distance between their \(Y_1\)-images equals the source spherical distance, so the short source arc is sent to a minimizing target arc. For a unit tangent \(v\) to the source arc,
\[
(Y_1\circ z)''=H_1^{-1}z''+iH_1^{-1}A_vv
=-Y_1(z)+iH_1^{-1}A_vv.
\]
A unit-speed target great circle satisfies \((Y_1\circ z)''=-Y_1(z)\), and therefore \(A_vv=0\). In diagonal form,
\begin{equation}\label{eq:null-chord}
A_vv=\sum_j\lambda_j\langle v,e_j\rangle^2e_j,
\qquad
A_v=\sum_j\lambda_j\langle v,e_j\rangle e_j\otimes e_j.
\end{equation}
It follows that \(A_v=0\) along the arc, and \eqref{eq:pencil} shows that \(\Psi\) is constant there. Each fibre is consequently compact and spherically convex.

Every fibre lies in an open hemisphere. If this failed, separation would put zero in its Euclidean convex hull. A shortest positive combination representing zero could be normalized through successive partial sums; short-arc convexity would keep these sums in the fibre and would eventually produce two opposite directions, a contradiction.

\subsection{The reciprocal law}
\begin{proposition}\label{prop:rankfib}
The angular rank and the nonzero ambient eigenlines are constant on each whole fibre of \(\Psi\). Moreover,
\[
\rank\dd\Psi=\rank C
\]
at every angular point.
\end{proposition}
\begin{proof}
Let \(L\) be the Euclidean radial two-plane spanned by a null chord. On the open cone over the chord, \(A_f=0\) for every \(f\in L\). For a fixed transverse vector \(e\), differentiating \([A_f,A_e]=0\) in the direction \(e\) and using full symmetry gives
\[
[\nabla^0_fA_e,A_e]=0.
\]
Choose \(e\) at one point to be a unit vector in a nonzero eigenline. While the corresponding eigenvalue remains simple and nonzero, the commutator identity shows that the off-diagonal derivative of its spectral projector vanishes. The line is therefore constant along the chord, and diagonal symmetry gives
\[
A_e=\lambda e\otimes e.
\]

For constant \(f,g\in L\), the coefficient of \(s^2\) in the \((g,e)\)-entry of \([A_f,A_e]\), evaluated at displacement \(se\), is
\[
\frac{\lambda}{2}\partial_f\partial_g\lambda
-(\partial_f\lambda)(\partial_g\lambda).
\]
Indeed,
\[
\nabla^0_eA_f=\nabla^0_fA_e=(\partial_f\lambda)e\otimes e,
\]
while full symmetry identifies the higher Cartesian derivatives with \(\partial_f\partial_g\lambda\) and \(\partial_g\lambda\). Vanishing of the coefficient is equivalent to
\begin{equation}\label{eq:reciprocal}
\partial_f\partial_g(\lambda^{-1})
=\frac{2\partial_f\lambda\,\partial_g\lambda
-\lambda\partial_f\partial_g\lambda}{\lambda^3}=0.
\end{equation}
Thus \(\lambda^{-1}\) is affine on each Euclidean chord. At a finite endpoint, \(\lambda\) can tend neither to zero, because its reciprocal remains bounded, nor to infinity, because \(A\) is smooth. The eigenline therefore persists at both endpoints. Applying the argument from every point of the fibre preserves all nonzero eigenlines and their rank.

Finally, the diagonal expansion of \(A_X\) and \eqref{eq:pencil} identify the rank of \(\dd\Psi\) with the number of independent nonzero angular eigenforms, which is the angular rank of \(C\).
\end{proof}

\begin{lemma}[Existence of a full-rank point]\label{lem:fullrank}
If \(A\) is not identically zero, then angular rank \(m\) occurs somewhere.
\end{lemma}
\begin{proof}
Write \(Y=Y_1\), and let
\[
b=\int_{S^m}Y(w)\,\dd w
\]
be its real ambient centroid. For every \(z,w\), the distance inequality gives
\[
\operatorname{Re}\langle Y(w),Y(z)\rangle\ge w\cdot z.
\]
Integration in \(w\) makes the right-hand side zero. The inequality is strict near \(w=-z\), because the image has no antipodal pair. Hence
\[
q_b(z):=\operatorname{Re}\langle b,Y(z)\rangle>0
\qquad(z\in S^m).
\]

Let \(L(\zeta)=\langle b,\zeta\rangle\), so that \(q_b=\operatorname{Re}(L\circ Y)\). At a global minimum of \(q_b\),
\[
\Hess q_b\succeq0.
\]
Since \(q_b>0\) and \(h\) is positive definite, this already gives the strict inequality
\begin{equation}\label{eq:height-positive}
\Hess q_b+q_bh\succ0.
\end{equation}

On the other hand, differentiating \eqref{eq:imm} gives
\begin{equation}\label{eq:height-cubic}
\Hess_{S^m}(L\circ Y)(X,Z)
+(L\circ Y)h(X,Z)
=i\,\dd(L\circ Y)(A_XZ).
\end{equation}
Taking real parts expresses the positive definite left-hand side as a symmetric bilinear form built from an insertion of \(A\). If an angular direction were null in every insertion, this form would vanish on that direction. Consequently every angular eigenline is nonzero at the minimum, proving full rank.
\end{proof}

\section{A two-dimensional leaf and the exclusion of rank \texorpdfstring{$m-2$}{m-2}}\label{sec:residual}
\subsection{Smooth eigenframes near a fibre}
Let \(K\) be a \(\Psi\)-fibre of rank \(r<m\), and put \(k=m-r\). By Proposition~\ref{prop:rankfib}, its \(r\) nonzero eigenlines are fixed ambient orthogonal lines, and the corresponding eigenvalues are uniformly bounded away from zero on \(K\). Their orthogonal complement cuts out a great sphere \(S^k\) containing \(K\).

Simple spectral projections give smooth extensions of these \(r\) eigenlines on a common neighborhood of \(K\). Choose a hemisphere chart containing \(K\). In gnomonic coordinates, \(K\) is convex and therefore has arbitrarily small convex open thickenings. On one such thickening, take simultaneous primitives \(x_i\) of the closed eigenforms \(\alpha_i\) from Lemma~\ref{lem:modal}. Since chords in \(K\) annihilate \(A\), each \(x_i\) is constant on \(K\); normalize all these constants to zero.

Along \(K\), the derivatives of the \(x_i\) in the \(r\) fixed ambient normal directions form a nonsingular diagonal matrix. The implicit function theorem and compactness give a common level leaf \(L\) that is a graph over a small thickening of \(K\) in \(S^k\). Local graphs agree on overlaps by uniqueness in the normal variables, and a finite subcover gives a uniform tubular radius.

Let \(\mathcal E\) be the orthogonal complement of the extended eigenlines, and define the restricted cubic
\[
T=C|_{\mathcal E^3}.
\]
It is an intrinsic commuting Codazzi cubic on \(L\): normal correction terms contain exactly one extended eigendirection and vanish. For \(X,Y\in\mathcal E\), the Codazzi equation also yields
\begin{equation}\label{eq:shape}
\lambda_i\langle\nabla_Xe_i,Y\rangle
=-T(X,Y,\Pi_{\mathcal E}\nabla_{e_i}e_i).
\end{equation}
This follows by comparing \((\nabla_{e_i}C)(X,Y,e_i)\) with \((\nabla_XC)(e_i,Y,e_i)\); the diagonal expansion eliminates the other normal terms.

\subsection{A separating domain}
On \(Z_0=\{T=0\}\), all leaf derivatives of \(\Psi\) vanish. On each connected component of a compact part of \(Z_0\), Sard's theorem for scalar functions shows that every real scalar entry of \(\Psi\) has measure-zero image; connectedness then makes that entry constant. In a compact neighborhood of \(K\) in \(L\), the component of \(Z_0\) containing \(K\) is therefore \(K\) itself.

Components and quasicomponents agree in a compact Hausdorff space. Thus a relatively clopen block separates \(K\) from the part of the zero set meeting the outer boundary. A smooth separator equal to one near this block and zero near its complement, followed by a regular intermediate level, gives a connected precompact smooth domain
\[
D_0\subset L,\qquad K\subset D_0,\qquad
\partial D_0\cap Z_0=\varnothing .
\]
The same separation construction will be used again in Section~\ref{sec:extension-modal}.

\subsection{The flow-area contradiction}
\begin{proposition}\label{prop:rankex}
There is no angular point of rank \(m-2\).
\end{proposition}
\begin{proof}
Suppose that \(K\) has rank \(m-2\). The construction above then gives a two-dimensional leaf \(L\). The Gauss equation and \eqref{eq:shape} imply that its Gaussian curvature satisfies \(\kappa=1\) on \(Z_0\). After shrinking \(D_0\), we may assume
\[
\kappa\ge\kappa_0>0\qquad\text{on }\overline{D_0}.
\]

On \(D_0\setminus Z_0\), pass to the finite cover of ordered, positively oriented orthonormal eigenframes for \(T\). This cover exists even when only one eigenvalue is nonzero, because the second line is then its orthogonal complement. Write
\[
T=\lambda_a(e_a^\flat)^3+\lambda_b(e_b^\flat)^3,
\qquad
\eta=\lambda_ae_a^\flat-\lambda_be_b^\flat,
\qquad
\omega=\langle\nabla^Le_a,e_b\rangle .
\]
The closed eigenform equations give
\[
\dd\eta=0,
\qquad
\lambda_a\omega(e_b)+\lambda_b\omega(e_a)=0.
\]
If \(\omega_a=\omega(e_a)\) and \(\omega_b=\omega(e_b)\), the second identity says that \((\omega_a,\omega_b)\) is proportional to \((\lambda_a,-\lambda_b)\), with factor
\begin{equation}\label{eq:beta}
\beta=\frac{\lambda_a\omega_a-\lambda_b\omega_b}
{\lambda_a^2+\lambda_b^2}.
\end{equation}
The denominator is nonzero on the cover. With the orientation convention
\[
\dd\omega=-\kappa\,\dd A_L,
\]
we obtain \(\dd\omega=\dd\beta\wedge\eta\), and hence
\begin{equation}\label{eq:area}
\eta\wedge\dd\beta=\kappa\,\dd A_L,
\qquad |\eta|=|T|.
\end{equation}

To use \eqref{eq:area} along the integral curves of \(\ker\eta\), we write
\[
\eta\wedge\dd\beta
=(\lambda_b\,e_a\beta+\lambda_a\,e_b\beta)\,\dd A_L.
\]
Choose the unit tangent \(V\) to \(\ker\eta\) so that
\[
V\beta=\frac{\kappa}{|\eta|}>0,
\qquad W:=\frac{V}{V\beta},\qquad W\beta=1.
\]
A short arc in a level set \(\beta=\beta_0\) is transverse to \(W\) and admits a coordinate \(s\) with \(\eta=\dd s\). The flow is injective on its maximal flow strip: \(\beta\) gives the time, and backward uniqueness gives the initial point. In the resulting coordinates \((s,t)\),
\[
\eta=\dd s,\qquad \dd\beta=\dd t,
\]
where the first identity follows from \(\mathcal L_W\eta=0\). Equation \eqref{eq:area} therefore becomes
\[
\dd s\wedge\dd t=\kappa\,\dd A_L.
\]
Since \(\kappa\) is bounded on \(\overline{D_0}\) and the cover of \(D_0\setminus Z_0\) has finitely many sheets, the strip has finite Euclidean area. By Fubini's theorem, for almost every initial point on the transversal, the maximal flow interval is bounded in both directions.

At either finite endpoint of this interval, the projected trajectory has a limit in \(\overline{D_0}\) because \(|W|=|\eta|/\kappa\) is bounded. Suppose the limit were an interior zero of \(T\). Let \(s\) denote arc length measured toward that endpoint and \(L_0\) its limiting value. Smoothness of \(T\) and the formula for \(V\beta\) give
\[
|T(\gamma(s))|\le C(L_0-s),
\qquad
\left|\frac{\dd\beta}{\dd s}\right|\ge\frac{c}{L_0-s},
\]
so by monotonicity \(\beta\) would be unbounded at a finite flow time, contrary to \(W\beta=1\). At an interior nonzero point, the finite cover allows the orbit to be continued. Thus almost every transversal orbit reaches \(\partial D_0\) in both time directions.

There is no zero of \(T\) on \(\partial D_0\), so \(\beta\) is uniformly bounded there. Monotonicity, density on each transversal, and continuity propagate this bound to all of \(D_0\setminus Z_0\).

We now show that this bound fails near \(K\). Since \(K\) is a nonempty compact proper subset of the connected leaf \(L\), it has a boundary point \(p\) in \(L\). Every neighborhood of \(p\) meets \(D_0\setminus Z_0\), since any connected neighborhood contained in \(Z_0\) would lie in its component \(K\). By density on each transversal, we can therefore choose trajectories that reach \(\partial D_0\) and whose starting points lie at distances \(r\to0\) from \(p\). Fix \(0<R<\operatorname{dist}(p,\partial D_0)\). For \(r<R\), follow each trajectory until it first reaches distance \(R\) from \(p\). Along that initial segment,
\[
|T|\le C(r+s),
\]
where \(s\) is arc length, and the required length is at least \(R-r\). Equation \eqref{eq:area} therefore forces a change
\[
|\Delta\beta|\ge c\log\frac{R}{r}.
\]
This diverges as \(r\to0\), contradicting the uniform bound on \(\beta\).
\end{proof}

\section{Completion in dimension four}\label{sec:four}
Suppose \(n=4\), so the indicatrix is \(S^3\). Proposition~\ref{prop:rankex} excludes rank one. Set
\[
Z=\{C=0\},\qquad U=S^3\setminus Z.
\]

\subsection{Topology of the zero set}
Each component of \(Z\) is an entire \(\Psi\)-fibre: the scalar application of Sard's theorem in Section~\ref{sec:residual} gives constancy of \(\Psi\) on the component, and Proposition~\ref{prop:rankfib} gives the reverse inclusion by rank and convexity. Every such component is therefore contractible.

Every positive-degree \v{C}ech cohomology class on \(Z\) vanishes. On each component it vanishes, and continuity of \v{C}ech cohomology makes it vanish on a relative neighborhood. Compactness and equality of components with quasicomponents provide a finite disjoint clopen refinement. Alexander duality consequently yields
\begin{equation}\label{eq:four-h1}
H_1(U;\Z)=0.
\end{equation}

On \(U\), the eigenlines form a smooth unordered triple; at a rank-two point, the remaining eigenline, whose eigenvalue is zero, is uniquely determined. The monodromy of the ordering is a homomorphism
\[
\pi_1(U)\longrightarrow S_3.
\]
Every nontrivial subgroup of \(S_3\) has nontrivial abelianization. Since \(H_1(U;\Z)=0\), the image is trivial. Thus the three sign-independent eigenforms \(\alpha_i\) admit global smooth labels on \(U\).

Extend each \(\alpha_i\) continuously by zero on \(Z\). To see that the extension is weakly closed, choose cutoffs \(\chi_\varepsilon\) vanishing near \(Z\), equal to one outside the \(\varepsilon\)-neighborhood, and satisfying \(|\dd\chi_\varepsilon|=O(\varepsilon^{-1})\). The estimate
\[
|\alpha_i|\le|C|\le C_0\operatorname{dist}(\cdot,Z)
\]
gives, for every smooth test form \(\eta\),
\[
\left|\int_{S^3}\chi_\varepsilon\alpha_i\wedge\dd\eta
-\int_{S^3}\alpha_i\wedge\dd\eta\right|
\longrightarrow0,
\]
while the cutoff derivative contributes at most a constant times the volume of the transition layer. Hence \(\alpha_i\) is closed in distributions. A continuous, distributionally closed one-form on the simply connected sphere has a \(C^1\) primitive, by local regularization and path integration.

\subsection{The regular-level contradiction}
In developed coordinates, \(\dd A=0\) gives a smooth primitive \(a\) of \(\tr A\) on the simply connected punctured space. On \(S^3\),
\[
\dd a=\sum_{i=1}^3\alpha_i,
\qquad |\dd a|^2=|C|^2.
\]
Choose a nonempty regular level \(N=\{a=a_0\}\) of the nonconstant function \(a\), and choose distinct real constants \(c_1,c_2,c_3\). The exact one-form
\[
\omega_c=\sum_{i=1}^3c_i\alpha_i
\]
cannot vanish identically on any tangent space \(T_zN\). Otherwise it would be proportional to \(\dd a\) at \(z\); independence of the active eigenforms would force two distinct coefficients \(c_i\) to agree.

A primitive of \(\omega_c\), however, has an extremum on the compact level \(N\). This contradiction completes the proof of Theorem~\ref{thm:main} for \(n=4\).

\section{Monodromy of the eigenframe in higher dimensions}\label{sec:modal-monodromy}
Suppose \(m\ge4\) and \(C\) is not identically zero. Define the high-rank set and its complement by
\[
U=\{\rank C\ge m-1\},
\qquad K_{\mathrm{low}}=S^m\setminus U.
\]
Proposition~\ref{prop:rankex} gives \(\rank C\le m-3\) on \(K_{\mathrm{low}}\). Since \(\rank\dd\Psi=\rank C\), the rank-refined Morse--Sard theorem \cite{Moreira} yields
\begin{equation}\label{eq:low-image-dimension}
\dim_{\mathrm H}\Psi(K_{\mathrm{low}})\le m-3.
\end{equation}
The compact metric image therefore has covering dimension at most \(m-3\).

Rank is constant on each whole \(\Psi\)-fibre, so the restriction
\[
\Psi:K_{\mathrm{low}}\longrightarrow\Psi(K_{\mathrm{low}})
\]
is proper and has contractible fibres. The Vietoris--Begle theorem and Alexander duality \cite{Begle,Hatcher} give
\begin{equation}\label{eq:high-perfect}
\widetilde H_0(U;\Z)=H_1(U;\Z)=0.
\end{equation}
If \(K_{\mathrm{low}}\) is empty, the conclusion is immediate. Lemma~\ref{lem:fullrank} makes \(U\) nonempty. Thus \(U\) is connected and \(\pi_1(U)\) is perfect. The transport argument below supplies the additional control needed to trivialize the finite monodromy representation.

On a small convex chart in \(U\), choose a smooth ordered signed eigenframe \((e_1,\ldots,e_m)\) with at least \(m-1\) nonzero eigenvalues. An insertion with distinct nonzero eigenvalues on these separated lines provides the smooth frame; its angular orthogonal complement supplies the remaining line. Keep the radial vector \(e_0=z\) separate, and write
\[
\theta_i=e_i^\flat,
\qquad \alpha_i=\lambda_i\theta_i.
\]
On connected overlaps, ordered signed frames differ by constant signed permutations fixing the radial slot. The eigenforms \(\alpha_i\) are sign-independent and closed by Lemma~\ref{lem:modal}.

\subsection{The atomic part of the connection}\label{subsec:atomic}
Let \(e_i\) denote the eigenline whose eigenvalue may vanish in a local chart. The hyperplane fields \(\ker\theta_i\) are integrable. Indeed, for distinct \(j,k\ne i\), the three-distinct-slot Codazzi identities show that \([e_j,e_k]\) has no \(e_i\)-component. In a foliated box, write
\[
\theta_i=g(x,t)\,\dd t,\qquad g>0,
\]
where \(x\) indexes connected plaques and \(t\) is the transverse coordinate. Closedness of \(\alpha_i\) gives
\[
\alpha_i=f'(t)\,\dd t,
\qquad Z_i:=\{\lambda_i=0\}=\{f'=0\}
\]
on the corresponding transverse levels.

On \(Z_i\), comparison of \((\nabla_{e_i}C)(e_i,e_j,e_j)\) and \((\nabla_{e_j}C)(e_i,e_i,e_j)\) gives
\[
\lambda_j\langle\nabla_{e_i}e_i,e_j\rangle=0
\qquad(j\ne i).
\]
Hence \(\nabla_{e_i}e_i=0\) on \(Z_i\). Together with integrability, this yields \(\dd\theta_i=0\) at the zero set, so \(g(x,t)=g_0(t)\) there.

On a bounded box, let \(\mathcal A_i\) be the countable set of atoms of the pushforward measure
\[
f_*\bigl(\mathbf 1_{Z_i}g_0\,\dd t\bigr).
\]
Retain only the atomic part
\begin{equation}\label{eq:atomic-beta}
\beta_i=\mathbf 1_{Z_i\cap f^{-1}(\mathcal A_i)}\,g_0(t)\,\dd t.
\end{equation}
This is the derivative of a Lipschitz function \(b_i(t)\). On overlaps whose charts use the same index for the possibly vanishing eigenvalue, transverse coordinates differ by a one-dimensional smooth change of variables, phases differ by a constant after that change, and orientations differ by a fixed sign. Atoms of positive mass in a smaller box occur in every larger comparison box; atoms occurring only in the larger list have zero mass on the smaller interval. The union of these discrepancies is null. If the two charts use different indices for the possibly vanishing eigenvalue, both eigenvalues are nonzero on their overlap and the two selections vanish.

The one-dimensional area formula shows that a transverse null discrepancy contributes zero along every rectifiable path, with path integral weighted by \(|t'(s)|\,\dd s\). The same observation justifies the chain rule for the Lipschitz primitive along such paths.

Let \(J_i\) be the constant skew matrix determined by
\[
J_ie_0=e_i,\qquad J_ie_i=-e_0,\qquad
J_ie_j=0\quad(j\ne0,i).
\]
Define the local atomic connection by
\begin{equation}\label{eq:atomic-connection}
\mathscr A_i=J_i\beta_i.
\end{equation}
Its transport in the \((0,i)\)-plane is
\[
s\longmapsto\exp\!\bigl(-J_i(b_i(t(s))-b_i(t(0)))\bigr).
\]
The overlap comparison makes the connection independent of the signed-frame chart. Transport depends locally only on the endpoints and is homotopy invariant: subdivide a homotopy square into pieces contained in such boxes.

\subsection{Generic representatives with nonstationary phases}
\begin{lemma}\label{lem:generic-loop}
Every based homotopy class in \(U\) contains a smooth representative \(\gamma:[0,L]\to U\) with the following properties:
\[
\frac{\dd}{\dd s}(\Phi_j-\Phi_k)\ne0
\quad\text{almost everywhere for }j\ne k,
\]
and
\[
\frac{\dd}{\dd s}\Phi_i\ne0
\quad\text{almost everywhere on }\{\lambda_i\circ\gamma\ne0\},
\]
where \(\Phi_j(s)=\int_0^s\alpha_j(\dot\gamma)\,\dd a\).
\end{lemma}
\begin{proof}
At each point of \(U\), the covectors \(\alpha_i-\alpha_j\) for distinct angular slots are nonzero, and \(\alpha_i\) is nonzero on the indicated set. In a coordinate chart, a perturbation with two independent bump parameters changes position and velocity independently on each compact interior subinterval. At a fixed position, the velocities violating one nonstationarity condition form a proper hyperplane and therefore have measure zero. Fubini's theorem handles the subinterval.

For one global finite-dimensional family, choose finitely many spanning sections of the pullback tangent bundle and multiply them by two scalar functions vanishing at the endpoints. On each interior subinterval one may use
\[
f_1(s)=s(L-s),\qquad f_2(s)=s^2(L-s),
\]
whose Wronskian is
\begin{equation}\label{eq:wronskian}
f_1f_2'-f_1'f_2=s^2(L-s)^2>0
\qquad(0<s<L).
\end{equation}
The exponential map along the loop converts these variations into variations of position and velocity. Their differentials are submersive on a uniform small parameter range over each compact interior subinterval. A countable exhaustion of \((0,L)\), followed by Fubini's theorem, excludes one common null set of parameters. Sufficiently small perturbations preserve the based homotopy class.
\end{proof}

\subsection{Comparison with the exact unitary transport}
Let \(\gamma\) be as in Lemma~\ref{lem:generic-loop}, and continue a smooth ordered signed frame along it. Let \(O(s)\) be the frame matrix with the radial column first, and define
\[
M=O^tO',
\qquad D_0=0,
\qquad D_j=\alpha_j(\dot\gamma),
\qquad \Phi_j(s)=\int_0^sD_j(a)\,\dd a.
\]
If \(\mathcal H_\sigma\) is the exact unitary transport in the fixed ambient frame, then \(\mathcal H_\sigma(0)=\mathcal H_\sigma(L)=I\). In the moving frame put
\[
K_\sigma=O^t\mathcal H_\sigma O(0).
\]
It satisfies
\begin{equation}\label{eq:moving-transport}
K_\sigma'=(-i\sigma\operatorname{diag}D-M)K_\sigma,
\qquad
K_\sigma(L)=P:=O(L)^tO(0).
\end{equation}
The term \(-M=-O^tO'\) is the moving-frame correction, and \(O^tA_{\dot\gamma}O\) is diagonal.

To cancel the diagonal oscillation, set
\[
J_\sigma=\operatorname{diag}(e^{i\sigma\Phi_j}),
\qquad V_\sigma=J_\sigma K_\sigma.
\]
Since \(J_\sigma'=i\sigma\operatorname{diag}(D_j)J_\sigma\), the diagonal terms cancel, leaving
\[
V_\sigma'=-J_\sigma MJ_\sigma^{-1}V_\sigma.
\]
At the endpoint,
\begin{equation}\label{eq:highpencil-endpoint}
V_\sigma(L)=\operatorname{diag}(e^{i\sigma\Phi_j(L)})P,
\qquad
(V_\sigma'V_\sigma^{-1})_{jk}
=-M_{jk}e^{i\sigma(\Phi_j-\Phi_k)}.
\end{equation}
Thus only phase differences between frame slots remain.

\subsection{The atomic endpoint equality}
We compare \eqref{eq:highpencil-endpoint} with the equation obtained by retaining only the atomic radial--angular phase contributions. The argument has three parts.

\textbf{High-frequency decay of the remaining terms.} Away from the radial--angular pairs whose angular eigenvalue may vanish, the primitives of the discarded amplitudes are uniformly \(o(1)\) as \(|\sigma|\to\infty\). Approximate each amplitude in \(L^1\) by smooth amplitudes supported on finitely many compact subintervals where the relevant phase derivative is nonzero. Integration by parts gives the bound, uniformly in the upper limit. For the retained radial--angular pair, restrict to
\[
Z_i^\gamma=\{s:\lambda_i(\gamma(s))=0\}.
\]
Duhamel's identity, integration by parts, and the \(L^1\)-bound on the derivatives show that the endpoint error is \(o(1)\); both propagators have norm one.

\textbf{Separating the atomic and nonatomic contributions.} For each retained pair define the finite positive measure
\[
\mu_i=(\Phi_i)_*\bigl(\mathbf 1_{Z_i^\gamma}|M_{0i}|\,\dd s\bigr).
\]
Keep only those times whose phase is an atom of \(\mu_i\). In the ordered Dyson expansion, the term of length \(d\) is the pushforward of a product of \(d\) signed coupling amplitudes on the ordered time simplex under a signed sum of \(d\) phases. Its total variation is bounded by the corresponding exponential-series term in the integrated coefficient norm.

For atomic times, the possible frequencies form a countable set. Every term in the difference from the retained propagator contains at least one diffuse time variable. Fixing the other variables, each prescribed frequency restricts that variable to a level of zero coupling mass; Fubini's theorem therefore makes the corresponding measure nonatomic. Summing the total variations shows that the full and atomic-only endpoints differ by a nonatomic measure.

\textbf{Wiener's mean-square formula.} For a finite complex measure \(\mu\), Appendix~\ref{app:tools} gives
\begin{equation}\label{eq:wiener-use}
\lim_{R\to\infty}\frac1{2R}\int_{-R}^{R}
|\widehat\mu(\sigma)|^2\,\dd\sigma
=\sum_{t\in\R}|\mu(\{t\})|^2.
\end{equation}
A nonatomic part therefore has zero mean square. Conversely, if a pure-point finite measure has zero mean square, multiplying its transform by the conjugate of one frequency and averaging, followed by Cauchy--Schwarz, shows that every coefficient vanishes. The exact endpoint in \eqref{eq:highpencil-endpoint} is pure point entrywise, while the discarded primitive error has vanishing squared mean. Hence the exact endpoint equals the atomic-only endpoint for every real \(\sigma\), including \(\sigma=0\).

\enlargethispage{\baselineskip}
At \(\sigma=0\), the atomic-only transport on each chart passage is precisely the parallel transport of the connection~\eqref{eq:atomic-connection}, with \(\beta_i\) given by~\eqref{eq:atomic-beta}. On each chart passage, \(M_{i0}=\theta_i(\dot\gamma)\), and the loop phase differs from \(f(t(s))\) by a constant. The area formula gives zero coupling measure to every transverse nonatomic level. Positive-mass atoms on a passage are atoms for the whole loop, while an atom present only in the larger chart has zero coupling on the passage. Thus the endpoint in moving coordinates is \(P\). Returning to the original frame cancels \(P\), so the atomic connection has trivial holonomy on generic representatives. Local flatness extends triviality to all loops.

\subsection{Triviality of the signed eigenframe monodromy}
Choose a global parallel trivialization of the atomic connection and send the radial section to
\[
F_0:U\longrightarrow S^m.
\]
In each local box, the change of trivialization rotates only one radial--angular plane. Consequently \(F_0\) is locally Lipschitz, and its image on that box lies in a fixed great circle or a single point. In the parallel trivialization, each angular frame vector has only a radial derivative along the image curve. The angular frame is therefore parallel for the round connection along \(F_0\circ\gamma\), and its endpoint transition agrees with the signed eigenframe monodromy up to the transition convention.

Compactness covers the image of a fixed loop \(\gamma\) by finitely many local boxes. Each has \(F_0\)-image in a fixed great circle or point. Merge coincident circles, subdivide at intersections, and let \(\Gamma_0\) be the component of the resulting finite graph containing \(F_0\circ\gamma\).

\eqref{eq:high-perfect} gives \([\gamma]\in\pi_1(U)^{(d)}\) for every \(d\). Only finitely many commutator identities are used at each stage; their loop and homotopy images have compact union, hence a finite local-box cover. The same construction, including the circles defining \(\Gamma_0\), yields a finite graph \(\Gamma_d\) containing \(\Gamma_0\) as a connected subgraph and all stage-\(d\) images. Hence
\[
[F_0\circ\gamma]\in\pi_1(\Gamma_d)^{(d)}
\qquad\text{for every }d.
\]
A spanning tree of \(\Gamma_0\) extends to one of \(\Gamma_d\), giving a free-group retraction that splits the inclusion. It follows that the image loop belongs to every derived subgroup of \(\pi_1(\Gamma_0)\). Their intersection is trivial by residual nilpotence of free groups \cite{Magnus}.

Round transport along the finite graph is homotopy invariant: use parallel frames along unique short edge paths in each small edge star, with locally constant transitions. This also covers paths with infinitely many partial retracings. The image loop therefore has trivial round transport, and all signed eigenframe monodromy on \(U\) is trivial. In particular, the eigenforms admit a global smooth ordering there.

\section{Extension of the eigenforms through lower ranks}\label{sec:extension-modal}
We extend the global eigenforms by descending induction on rank. The induction hypothesis at rank \(r\), where \(1\le r\le m-3\), is that continuous labels have already been assigned at every point of rank greater than \(r\).

\subsection{A product neighborhood of a rank-\texorpdfstring{$r$}{r} fibre}
At a point of rank \(r\), let \(K\) be its complete \(\Psi\)-fibre. Proposition~\ref{prop:rankfib} gives \(r\) fixed ambient eigenlines throughout \(K\), with eigenvalues uniformly bounded away from zero and infinity. One insertion with sufficiently disparate projections on these fixed axes has \(r\) distinct nonzero isolated eigenvalues simultaneously on \(K\). Tangential projection leaves these projections unchanged on \(K\).

The resulting \(r\) smooth eigendirections extend to a small convex gnomonic neighborhood. Integrate their closed eigenforms to obtain coordinates \(x_1,\ldots,x_r\). These coordinates are independent and constant on null chords of \(K\). Their common level leaf \(L\), of dimension
\[
k=m-r,
\]
contains \(K\). Since the joint derivative normal to the great subsphere orthogonal to the fixed axes is uniformly invertible along \(K\), the compact implicit-function argument gives a common level graph around \(K\).

Let \(\mathcal E\) be the orthogonal complement of the extended eigendirections on \(L\), and set
\[
T=C|_{\mathcal E^3},\qquad Z=\{T=0\}.
\]
The separation construction in Section~\ref{sec:residual} gives a connected relatively compact smooth domain \(D\subset L\) such that
\[
K\subset D,\qquad \partial D\cap Z=\varnothing.
\]
More precisely, Sard's theorem for scalar functions shows that every component of the zero set in a compact enlarged leaf domain maps to a point under \(\Psi\). The component containing \(K\) equals \(K\), and equality of components with quasicomponents supplies the clopen separation required for the smooth domain. The construction works in any prescribed neighborhood of \(K\).

Every component of \(Z\) in \(D\) is a complete frame fibre. Constancy of \(\Psi\) follows from scalar Sard. Conversely, a chord lying in a \(\Psi\)-fibre preserves rank and the fixed eigenlines, so its coordinates \(x_i\) remain constant while it stays in the chart. A first exit through \(\partial D\) would land in \(Z\), which is excluded. The convex fibre is therefore contained in \(D\) and equals the zero-set component.

The positive-degree \v{C}ech cohomology of this compact zero set vanishes. Its proper frame map has contractible fibres and totally disconnected compact image: preimages of connected subsets under a closed surjection with connected fibres are connected. The Vietoris--Begle theorem applies, and relative Alexander duality in the \(k\)-dimensional leaf gives
\begin{equation}\label{eq:relative-duality}
H_1(D,D\setminus Z;\Z)
=\check H^{k-1}(Z\cap D;\Z)=0.
\end{equation}
The pair sequence then shows that \(D\setminus Z\) is connected. Equivalently, one may excise to a neighborhood of \(Z\cap D\) and use a collar to push the boundary into the interior. The zero-free boundary makes this complement nonempty.

\subsection{Propagation through the product}
Flow \(D\) for a short uniform time along \(e_i/\lambda_i\), successively for each extended eigendirection. These flows need not commute, but
\[
\dd x_j(e_i/\lambda_i)=\delta_{ij}
\]
shows that the coordinates \(x_i\) record the successive flow times. Applying the inverse flows in reverse order recovers the initial point of \(L\). Thus the flows define a product neighborhood \(N\) over a small box.

For \(X,Y,V\in\mathcal E\), the mixed Codazzi equation reads
\begin{equation}\label{eq:mixed-codazzi}
(\nabla^{\mathcal E}_{e_i}T)(X,Y,V)
=-T(\operatorname{pr}_{\mathcal E}\nabla_Xe_i,Y,V).
\end{equation}
It follows by exchanging the differentiation slot with the first cubic slot; all terms containing one extended eigendirection and two directions in \(\mathcal E\) vanish. Along each extended flow, \eqref{eq:mixed-codazzi} is a homogeneous linear tensor equation. It preserves both \(T=0\) and \(T\ne0\), so the higher-rank part of \(N\) is connected and nonempty, while the lateral boundary is zero-free.

A rank-\(r\) fibre meeting \(N\) stays wholly in \(N\): its null chords can neither cross a face at a different \(x_i\)-value nor cross the zero-free lateral boundary. On the higher-rank part of \(N\), each extended eigendirection has a fixed inherited global slot, by separation and connectedness. Assign that slot on rank \(r\), and set all remaining slots to zero. The extension is continuous because the remaining eigenforms are bounded by \(|T|\).

If two product neighborhoods contain the same rank-\(r\) point, they contain its whole frame fibre. A smaller product inside their intersection has nonempty higher-rank part, where the two assignments agree. Descending through all positive ranks and extending every slot by zero at rank zero gives global continuous eigenforms, since \(|\alpha_i|\le|C|\). This construction orders the eigenforms, not the individual zero eigenspaces.

\subsection{Lipschitz regularity and global primitives}
Each extended eigenform \(\alpha_i\) is locally Lipschitz. On its nonzero locus, it is the smooth form \(\lambda e^\flat\) of a locally isolated eigendirection, and
\begin{equation}\label{eq:eigenform-derivatives}
X\lambda=(\nabla_XC)(e,e,e),
\qquad
\lambda\langle\nabla_Xe,v\rangle
=(\nabla_XC)(e,e,v)\quad(v\perp e).
\end{equation}
Thus its derivative is locally bounded up to the zero set by \(\nabla C\). Integrating this bound along the open nonzero intervals of a coordinate segment, and using continuity and vanishing on the complement, gives the Lipschitz estimate across an arbitrary zero set.

The weak derivative vanishes almost everywhere on the zero set, by differentiability and density there. Since \(\alpha_i\) is closed on its nonzero locus, it is closed in distributions on the whole sphere. Local mollification and the Poincar\'e lemma give \(C^{1,1}\) primitives, which patch globally because \(S^m\) is simply connected:
\begin{equation}\label{eq:global-primitives}
\alpha_i=\dd\phi_i,
\qquad \phi_i\in C^{1,1}(S^m).
\end{equation}
The primitives \(\phi_i\) are smooth on \(U\).

\section{A regular level set and the final contradiction}\label{sec:phase-fibre}
Put \(d=m-2\), choose distinct real numbers \(a_1,\ldots,a_m\), and form the Vandermonde matrix with columns
\[
(1,a_i,\ldots,a_i^d)^t.
\]
Let \(P_0\) be the matrix formed by its first \(d\) rows, and let \(c_0\) be its last row. Using the primitives from \eqref{eq:global-primitives}, define
\[
\mathcal P=P_0(\phi_1,\ldots,\phi_m)^t,
\qquad
\mathcal Q=c_0(\phi_1,\ldots,\phi_m)^t.
\]
On \(U\), the active eigenforms are independent. Vandermonde minors therefore give
\begin{equation}\label{eq:vandermonde-rank}
\rank\dd\mathcal P=d,
\qquad
\rank\begin{pmatrix}\dd\mathcal P\\\dd\mathcal Q\end{pmatrix}=d+1.
\end{equation}
The map \(\mathcal P\) is smooth on \(U\) and \(C^{1,1}\) on the whole sphere. Its low-rank image requires a separate estimate because ordinary smooth Sard theory is not available globally in this regularity class.

\subsection{The low-rank image has measure zero}
\begin{lemma}\label{lem:low-null}
With the notation of Section~\ref{sec:modal-monodromy},
\[
|\mathcal P(K_{\mathrm{low}})|=0.
\]
\end{lemma}
\begin{proof}
At a point of positive low rank \(r\), take the product neighborhood constructed in Section~\ref{sec:extension-modal}. Project the target away from the \(r\) independent columns of \(P_0\) corresponding to the extended eigendirections. Every other primitive is constant along the extended flows, because its differential annihilates their directions. After projection, the map reduces to a \(C^{1,1}\) map of the fixed leaf alone:
\begin{equation}\label{eq:reduced-map}
\mathcal R:D\longrightarrow\R^{k-2},
\qquad |\dd\mathcal R|\le C|T|,
\qquad k=m-r.
\end{equation}
We prove that \(\mathcal R(Z)\) is null. For rank zero, the same estimate applies directly on an angular chart with \(k=m\), \(T=C\), and without the extended flows.

For \(k\ge4\), the two local strata give the following covering and oscillation estimates:
\begin{center}
\small
\begin{tabular}{>{\raggedright\arraybackslash}p{0.22\textwidth}>{\centering\arraybackslash}p{0.22\textwidth}>{\centering\arraybackslash}p{0.19\textwidth}>{\centering\arraybackslash}p{0.19\textwidth}}
\toprule
Stratum at a zero center & Number of radius-\(\rho\) balls & Oscillation of \(\mathcal R\) & Upper image dimension \\
\midrule
\(\dd T\ne0\) & \(O(\rho^{-(k-1)})\) & \(O(\rho^2)\) & \((k-1)/2\) \\
\(\dd T=0\) & \(O(\rho^{-k})\) & \(O(\rho^3)\) & \(k/3\) \\
\bottomrule
\end{tabular}
\end{center}
In the first case, a component of \(T\) with nonzero differential defines a smooth hypersurface containing the local zero set. In the second, Taylor's theorem and \(|\dd\mathcal R|\le C|T|\) give cubic oscillation. Both upper dimensions are strictly less than \(k-2\) when \(k\ge4\), so the image is null in the projected target.

For \(k=3\), the target is one-dimensional. On the first stratum, \(\mathcal R\) is a scalar \(C^{1,1}\) function on a smooth surface, with zero differential on the indicated subset. Its image has length zero by the borderline scalar \(C^{1,1}\) Morse--Sard estimate \cite{Moreira}. The required estimate can also be seen directly. At a density-one point of the subset, the maximum distance to the subset in a radius-\(\rho\) coordinate ball is \(o(\rho)\); a proportionate hole would contradict density one. Lipschitz continuity of the differential therefore gives
\begin{equation}\label{eq:borderline-osc}
\operatorname{osc}_{B_\rho}\mathcal R=o(\rho^2).
\end{equation}
For a fixed tolerance, the \(5r\) covering lemma gives disjoint balls whose fivefold dilations cover the subset, with the sum of squared radii bounded on a compact chart. Equation \eqref{eq:borderline-osc} then bounds the image length by an arbitrarily small multiple of that sum. The density-exceptional set has surface measure zero, and the uniform quadratic estimate makes its image null through a Hausdorff two-measure cover.

For the second \(k=3\) stratum, use a smooth hypersurface defined by a component of \(\dd T\) when \(\dd^2T\ne0\), together with cubic oscillation. When \(\dd^2T=0\), use quartic oscillation and an ambient cover. The respective upper image dimensions are
\[
\frac23<1,
\qquad
\frac34<1.
\]
Thus \(\mathcal R(Z)\) is null in all cases.

On each product, the rank-\(r\) image lies over this null set in the projected target, and Fubini's theorem makes it null in the original target as well. A countable compact-chart exhaustion and second countability of the sphere complete the proof.
\end{proof}

\subsection{The contradiction}
The high-rank image \(\mathcal P(U)\) contains an open set, because \(U\) is nonempty and \(\mathcal P\) is submersive there. By Lemma~\ref{lem:low-null}, choose a value
\[
p\in\mathcal P(U)\setminus\mathcal P(K_{\mathrm{low}})
\]
lying in that open set. Its full preimage
\[
N=\mathcal P^{-1}(p)
\]
is a nonempty smooth compact level set contained in \(U\).

The differential of \(\mathcal Q\) is nowhere zero on \(TN\). Otherwise it would vanish on
\[
T_zN=\ker\dd\mathcal P_z
\]
at some \(z\in N\), making it a linear combination of the \(d\) rows of \(\dd\mathcal P\). This contradicts the augmented rank \(d+1\) in \eqref{eq:vandermonde-rank}.

On the other hand, the restriction \(\mathcal Q|_N\) has an extremum because \(N\) is compact. At that extremum, \(\dd(\mathcal Q|_N)=0\). This contradiction shows that \(C=0\) for \(m\ge4\) and completes the proof of Theorem~\ref{thm:main}.

\appendix
\section{Two technical tools}\label{app:tools}
\subsection{The dimension of a smooth rank image}\label{app:rankimage}
For completeness, we record the rank-image estimate used above: a smooth map \(f\) on an \(m\)-manifold satisfies
\begin{equation}\label{eq:rank-image}
\dim_{\mathrm H}f(\{\rank\dd f\le r\})\le r.
\end{equation}
This is also a consequence of the rank-refined Morse--Sard theorem \cite{Moreira}. The following local argument proves the required version.

Stratify the domain by exact rank \(s\le r\). At a point of rank \(s\), a nonvanishing minor gives local source and target coordinates in which
\[
f(u,v)=(u,g(u,v)),\qquad \dim u=s.
\]
The exact-rank-\(s\) set is \(\{D_vg=0\}\). Decompose it according to the first nonzero derivative in the \(v\)-variables, of order \(j\ge2\), or according to the absence of all such derivatives.

In the first case, a component of a derivative of order \(j-1\) vanishes and has a nonzero \(v\)-derivative. On countably many charts, its zero set is a smooth graph in one \(v\)-variable. The restriction of \(f\) still has rank \(s\) at the marked points: it has at most the original rank and retains the \(s\) outputs \(u\). Induction on \(\dim v\) treats this case.

On the remaining all-\(v\)-flat set, cover a compact coordinate box by rectangles of side \(\varepsilon^N\) in \(u\) and \(\varepsilon\) in \(v\), recentered at one marked point in each occupied rectangle. Taylor's theorem in \(v\) and the Lipschitz estimate in \(u\) give
\[
\operatorname{diam}f(\mathcal Q)=O(\varepsilon^N)
\]
for each rectangle \(\mathcal Q\). The number of rectangles is
\[
O(\varepsilon^{-Ns-(m-s)}).
\]
Hence the image dimension is at most
\[
s+\frac{m-s}{N}
\]
for every \(N\), and letting \(N\to\infty\) proves \eqref{eq:rank-image}. The same argument without \(u\)-variables covers \(s=0\). For the application to \(\Psi\), regard the target as the real Euclidean space of matrix entries.

\subsection{Fourier measures and signed eigenframe transport}
Use the convention
\[
\widehat\mu(\sigma)=\int e^{i\sigma t}\,\dd\mu(t)
\]
for a finite complex measure \(\mu\). Wiener's formula states that
\begin{equation}\label{eq:wiener}
\lim_{R\to\infty}\frac1{2R}\int_{-R}^{R}
|\widehat\mu(\sigma)|^2\,\dd\sigma
=\sum_{t\in\R}|\mu(\{t\})|^2.
\end{equation}
To verify it, expand the squared transform as a double integral against \(\mu\otimes\overline\mu\). The averaged sinc kernel is bounded by one, tends to one on the diagonal of \(\R^2\), and tends to zero away from it. Dominated convergence gives \eqref{eq:wiener}.

In particular, the nonatomic part contributes zero to the mean square. If a pure-point finite measure has zero mean square, then all of its point masses vanish. This is the fact used to identify the exact and atomic transport endpoints in Section~\ref{sec:modal-monodromy}.

\section*{Acknowledgement}
The authors gratefully acknowledge the support of the Fundamental and Interdisciplinary Disciplines Breakthrough Plan of the Ministry of Education of China (JYB2025XDXM112).

The authors used AI tools to assist in developing and checking proofs, polishing the manuscript, and improving its readability. The authors are solely responsible for verifying all arguments and calculations and for the final content.

\medskip

{\small
\noindent\textbf{Zhuoqi Li}\par
Dongguan Middle School Songshan Lake School, Dongguan, Guangdong, China\par
E-mail address: \href{mailto:lizhuoqi1997@icloud.com}{lizhuoqi1997@icloud.com}

\smallskip
\noindent\textbf{Jianyu Mao}\par
School of Mathematical Sciences, Shanghai Key Laboratory of PMMP, East China Normal
University, Shanghai 200241, China\par
E-mail address: \href{mailto:1430658938@qq.com}{1430658938@qq.com}

\smallskip
\noindent\textbf{Linfeng Zhou}\par
School of Mathematical Sciences, Shanghai Key Laboratory of PMMP, East China Normal
University, Shanghai 200241, China\par
E-mail address: \href{mailto:lfzhou@math.ecnu.edu.cn}{lfzhou@math.ecnu.edu.cn}
\par}

\end{document}